\documentclass[12pt,leqno]{amsart}

\usepackage[a4paper,margin=25mm]{geometry}
\usepackage{amsmath,amssymb}

\newtheorem{theorem}{Theorem}
\newtheorem{lemma}[theorem]{Lemma}
\newtheorem{proposition}[theorem]{Proposition}
\newtheorem{corollary}[theorem]{Corollary}
\theoremstyle{definition}
\newtheorem{example}[theorem]{Example}

\title{Kobayashi visibility of $\Bbb C$-strictly convex domains}
\author{Nikolai Nikolov}

\address{Institute of Mathematics and Informatics, Bulgarian Academy
of Sciences, Acad. G. Bonchev 8, 1113 Sofia, Bulgaria
\vspace{1mm}
\newline Faculty of Information Sciences,
State University of Library Studies and Information Technologies,
Shipchenski prohod 69A, 1574 Sofia, Bulgaria}
\email{nik@math.bas.bg}

\thanks{The author was partially supported by the Bulgarian National Science
Fund, Ministry of Education and Science of Bulgaria under contract KP-06-N82/6.}


\begin{document}

\begin{abstract} We show that any bounded domain in $\Bbb C^N$ which is
$\Bbb C$-strictly convexifiable at every boundary point is visible with
respect to the Kobayashi distance. No boundary regularity is assumed.
We also prove that every complex geodesic of a bounded $\Bbb C$-strictly
convex domain extends continuously and injectively to the closed disc,
and that any two distinct points of the closure lie on such a geodesic.
A strictly convex example shows that the geodesic need not be unique.
\end{abstract}

\maketitle

Let $D\subset\Bbb C^N$ be a bounded domain such that $(D,k_D)$ is a geodesic
metric space, where $k_D$ denotes the Kobayashi distance. A real Kobayashi geodesic
is an isometric embedding $\gamma:I\to(D,k_D)$, where $I\subset\Bbb R$ is an interval
endowed with the Euclidean distance. A pair of distinct points $p,q\in\partial D$
is called \emph{visible} if there exist neighborhoods $U$ of $p$ and $V$ of $q$ and a
compact set $K\subset D$ such that every geodesic joining a point of $U\cap D$
to a point of $V\cap D$ intersects $K$. We say that $(D,k_D)$ is \emph{visible}
if every pair of distinct boundary points is visible.

In terms of visible pairs, \cite[Conjecture~3.5]{BO} can be reformulated as
follows: if $D\subset\Bbb C^N$ is a bounded convex domain and $p,q\in\partial D$
are distinct points such that the line segment $[p,q]$ lies in
$\partial D$ and $(p+\Bbb C(q-p))\cap D\neq\varnothing$, then $\{p,q\}$
is visible.
The following example shows that this assertion fails in general.

\begin{example}\label{1}
Let $\Bbb D\subset\Bbb C$ be the unit disc,
$S=\{z\in\Bbb D:\operatorname{Im}z>0\}$ and $D=S\times\Bbb D$.
The pair $\{p,q\}$, where $p=(-1,0)$ and $q=(1,0)$, is not visible,
although $[p,q]\subset\partial D$ and
$(p+\Bbb C(q-p))\cap D=S\times\{0\}$.
\end{example}

\begin{proof}
Since $S$ is a Jordan domain, we may choose a real geodesic $\alpha:\Bbb R\to S$
such that $\alpha(t)\to\pm1$ as $t\to\pm\infty$. Set
$\gamma_j(t)=\bigl(\alpha(t),\tanh(j-|t|)\bigr)$ for $|t|\le j$.
By the product formula (see, e.g., \cite[Theorem~3.7.2]{JP}), $\gamma_j$ is a geodesic
and, for $o=(\alpha(0),0)$, $k_D(o,\gamma_j(t))=\max\{|t|,j-|t|\}\ge j/2$.
Hence $\{p,q\}$ is not visible.
\end{proof}

Recall that a domain $D\subsetneq\Bbb C^N$ is called \emph{$\Bbb C$-strictly convex}
if it is convex and every complex affine line disjoint from $D$ meets
$\partial D$ in at most one point.

It is noted in \cite{BO} that Conjecture~3.5 there would imply the
visibility of every bounded $\Bbb C$-strictly convex domain. Despite
Example~\ref{1}, this consequence turns out to be true.

\begin{theorem}\label{2}
Let $D\subset\Bbb C^N$ be a bounded $\Bbb C$-strictly convex domain.
Then $(D,k_D)$ is visible.
\end{theorem}

The strictly convex case of Theorem~\ref{2} was proved in \cite{NS}.
The proof below follows the same scheme; the new ingredient is the
following key lemma.

\begin{lemma}\label{3}
Let $D\subsetneq\Bbb C^N$ be a convex domain with Kobayashi
pseudodistance $k_D$, and let $o\in D$. If $p,q\in\partial D$, $p\neq q$,
and $(p+\Bbb C(q-p))\cap D\neq\varnothing$, then
\begin{equation}\label{e1}
\limsup_{(z,w)\to(p,q)}\bigl(k_D(o,z)-k_D(z,w)\bigr)<\infty.
\end{equation}
\end{lemma}

\begin{proof}
Set $A_{z,w}(\zeta)=z+\zeta(w-z)$. Choose $\tau\in\Bbb C\setminus\Bbb R$
such that $A_{p,q}(\tau)\in D$, and let $T$ be the closed triangle with
vertices $0,1,\tau$. Fix $\zeta_0\in T^\circ$. By convexity,
$A_{p,q}(\zeta_0)\in D$. Hence, for $z,w\in D$ sufficiently close to $p,q$,
respectively, we have $A_{z,w}(\tau)\in D$ and $A_{z,w}(\zeta_0)\in K$,
where $K\subset D$ is a fixed compact set. In particular,
$A_{z,w}(T)\subset D$.

Put $a=k_D(o,z)$, $b=k_D(z,w)$, and $M=a-b$.
By Lempert's theorem and a normal family argument, there exists a holomorphic
map $f:D\to\Bbb D$ such that $f(o)=0$ and $f(z)=\tanh a$.
Since the $k_D$-balls are convex (see, e.g., \cite[Lemma~5.4]{F}),
$[z,w]\subset\{u\in D:k_D(z,u)\le b\}$.
By contractivity, $f([z,w])$ lies in the closed hyperbolic disc with center
$\tanh a$ and radius $b$. This is a Euclidean disc with real diameter endpoints
$\tanh(a-b)$ and $\tanh(a+b)$, so
\begin{equation}\label{e2}
\max_{u\in[z,w]}|1-f(u)|\le 1-\tanh M<2e^{-2M}.
\end{equation}

Let $\theta=\omega_{T^\circ}(\zeta_0,[0,1])\in(0,1)$, where $\omega$
denotes harmonic measure. Applying the two-constants theorem to
$\log|1-f\circ A_{z,w}|$ on $T^\circ$, we obtain from \eqref{e2} that
$$|1-f(A_{z,w}(\zeta_0))|<(2e^{-2M})^\theta 2^{1-\theta}
=2e^{-2\theta M}.$$
On the other hand, $f(o)=0$ and contractivity give
$$|f(A_{z,w}(\zeta_0))|\le
\tanh\!\left(\max_{u\in K}k_D(o,u)\right)=:\rho<1.$$
These estimates give $1-\rho<2e^{-2\theta M}$, i.e.,
$M<\frac{1}{2\theta}\log\frac{2}{1-\rho}$,
which proves \eqref{e1}.
\end{proof}

\begin{proof}[Proof of Theorem~\ref{2}]
Fix $o\in D$ and consider the Gromov product
$$(x|y)_o=\frac12\bigl(k_D(x,o)+k_D(y,o)-k_D(x,y)\bigr),\qquad x,y\in D.$$
By \cite[Proposition~2.5]{BNT}, $(D,k_D)$ is visible if and only if, for any
two distinct points $p,q\in\partial D$,
\begin{equation}\label{e3}
\limsup_{(x,y)\to(p,q)}(x|y)_o<\infty.
\end{equation}

Suppose that $(D,k_D)$ is not visible. Then there exist two distinct points
$p,q\in\partial D$ and sequences $x_j\to p$, $y_j\to q$ such that
$m_j=(x_j|y_j)_o\to+\infty$. Let $\sigma_j$ be a $k_D$-geodesic from
$x_j$ to $y_j$. Since $0\le k_D(o,x_j)-m_j\le k_D(x_j,y_j)$, we may choose
$z_j\in\sigma_j$ so that $k_D(x_j,z_j)=k_D(o,x_j)-m_j$.
Then $k_D(y_j,z_j)=k_D(o,y_j)-m_j$ and $k_D(o,z_j)\ge m_j$.
After passing to a subsequence, $z_j\to r\in\partial D$.
Interchanging $x_j$ and $y_j$ if necessary, we may assume that $p\neq r$.
By $\Bbb C$-strict convexity, $(p+\Bbb C(r-p))\cap D\neq\varnothing$.
Lemma~\ref{3} now contradicts
$k_D(o,x_j)-k_D(x_j,z_j)=m_j\to+\infty$.
\end{proof}

The proofs of \cite[Proposition~2.5]{BNT} and Theorem~\ref{2} show
that if $D\subset\Bbb C^N$ is a bounded convex domain and
$p,q\in\partial D$ are distinct points such that every complex affine
line passing through $p$ or $q$ and another point of $\partial D$
meets $D$, then $\{p,q\}$ is visible.

Theorem~\ref{2} also has a local version. Recall that a domain
$D\subsetneq\Bbb C^N$ is called \emph{$\Bbb C$-strictly convexifiable}
at $p\in\partial D$ if there exist a neighborhood $U$ of $p$ and a
biholomorphism $\Phi:U\to\Phi(U)$ such that $G=\Phi(D\cap U)$ is
$\Bbb C$-strictly convex.

Let $D$ be bounded and $\Bbb C$-strictly convexifiable at every boundary
point. The local convex models can be chosen bounded, so $D$ is locally
complete hyperbolic and hence complete hyperbolic (see, e.g.,
\cite[Theorem~14.5.5]{JP}). In particular, $(D,k_D)$ is a geodesic
metric space.

Arguing as in the proof of \cite[Corollary~3]{NS}, we obtain the following
extension of Theorem~\ref{2}, confirming \cite[Conjecture]{NS}.

\begin{proposition}\label{4}
Let $D\subset\Bbb C^N$ be a bounded domain which is $\Bbb C$-strictly
convexifiable at every boundary point. Then $(D,k_D)$ is visible.
\end{proposition}

By completeness and visibility, every real Kobayashi geodesic of such a
domain extends continuously to the closure of its parameter interval in
$[-\infty,+\infty]$, with values in $\overline D$. Any two distinct
points of $\overline D$ are the endpoints of such an extension
(see, e.g., \cite[Lemma~3.1]{BNT} and its proof).
We shall see (Proposition~\ref{7}) that the two endpoints of any real
Kobayashi geodesic $\gamma:\Bbb R\to D$ are distinct (i.e., $\gamma$
is not a loop) if, for example, $\partial D$ is $C^1$-smooth.

Recall that a complex geodesic is a holomorphic isometric embedding
$\varphi:(\Bbb D,k_{\Bbb D})\to(D,k_D)$.
By \cite[Proposition~1, Theorem~10 and Proposition~11]{NZ}, any two distinct
interior points of a bounded $\Bbb C$-strictly convex domain are joined by
a unique real Kobayashi geodesic and hence lie on a unique complex
geodesic, up to reparametrization.
Theorem~\ref{2} and \cite[Proposition~4 and Corollary~6]{N} immediately
give the following boundary properties of these geodesics.

\begin{corollary}\label{5}
Let $D\subset\Bbb C^N$ be a bounded $\Bbb C$-strictly convex domain.
\begin{enumerate}
\item[\rm(i)] Every complex geodesic $\varphi:\Bbb D\to D$ extends to a
continuous map $\varphi:\overline{\Bbb D}\to\overline D$, with
$\varphi(\partial\Bbb D)\subset\partial D$.
\item[\rm(ii)] For any two distinct points $p,q\in\overline D$, there
exists a complex geodesic $\varphi$ such that
$p,q\in\varphi(\overline{\Bbb D})$.
\end{enumerate}
\end{corollary}

The first assertion proves \cite[Conjecture~1.7]{M} on the continuous
extension of complex geodesics of bounded $\Bbb C$-strictly convex
domains to $\overline{\Bbb D}$, even without the $C^1$-regularity assumption.

The extension in (i) is in fact injective. To see this, recall that every
complex geodesic $\varphi$ of a bounded convex domain $D$ admits a
\emph{Lempert left inverse}, i.e., a holomorphic map $F:D\to\Bbb D$
such that $F\circ\varphi=\operatorname{id}$ on $\Bbb D$ and
$F^{-1}(\lambda)=D\cap H_\lambda$ for an affine complex hyperplane
$H_\lambda$, $\lambda\in\Bbb D$ (see, e.g., \cite[Theorem~2.1]{Z} and
\cite[Section~11.2]{JP}).

\begin{proposition}\label{6}
Let $D\subset\Bbb C^N$ be a bounded $\Bbb C$-strictly convex domain, and
let $F$ be a Lempert left inverse of a complex geodesic $\varphi$ of $D$.
Then $F$ extends continuously to $\overline D$.
\end{proposition}

In particular, $F\circ\varphi=\operatorname{id}$ on $\overline{\Bbb D}$,
and hence the extension of $\varphi$ in Corollary~\ref{5}(i) is injective.

The $\Bbb C$-strict convexity in Proposition~\ref{6} is essential: in the
diamond $\{z\in\Bbb C^2:|z_1|+|z_2|<1\}$, the Lempert left inverse
$z_1/(1-z_2)$ of the
complex geodesic $\lambda\mapsto(\lambda/2,1/2)$ does not extend
continuously to $(0,1)$ (see \cite[Example~2.4 and the remark after
Proposition~3.2.1]{C}).

\begin{proof}
We may write $H_\lambda=\{x\in\Bbb C^N:u_x(\lambda)=0\}$, where
$u_x(\lambda)=dF_{\varphi(\lambda)}(x-\varphi(\lambda))$.
We first observe the following:
\begin{itemize}
\item[$(*)$] If $\lambda_j\to\zeta\in\partial\Bbb D$, $x_j\in H_{\lambda_j}$
and $x_j\to p\in\partial D$, then $\varphi(\zeta)=p$.
\end{itemize}
Indeed, after passing to a subsequence, $H_{\lambda_j}\to H$, where the
hyperplane $H$ contains $p$ and $\varphi(\zeta)$. Moreover,
$H\cap D=\varnothing$, since otherwise there exist
$w_j\in H_{\lambda_j}\cap D$ converging to some $w\in H\cap D$, whereas
$F(w_j)=\lambda_j\to\zeta$. So $\varphi(\zeta)=p$ by $\Bbb C$-strict
convexity.

Fix $p\in\partial D$, and let $B(p,r)$ be the ball with center $p$ and
radius $r$. Since $D$ is convex, the cluster set
$C_p(F)=\bigcap_{r>0}\overline{F(D\cap B(p,r))}\subset\overline{\Bbb D}$
is connected. Let $\lambda\in C_p(F)$, and take $z_j\in D$, $z_j\to p$,
with $\lambda_j=F(z_j)\to\lambda$. Since $z_j\in H_{\lambda_j}$, we get
$\varphi(\lambda)=p$ if $\lambda\in\partial\Bbb D$, by $(*)$, and
$u_p(\lambda)=0$ if $\lambda\in\Bbb D$.

Suppose now that $F$ does not extend continuously to $p$, i.e., $C_p(F)$ 
is not a singleton. Being connected, $C_p(F)$ then has no
isolated points. If it contains a point of $\Bbb D$, then the zeros of
$u_p$ are not isolated, so $u_p\equiv0$, and $(*)$ gives $\varphi=p$ on
$\partial\Bbb D$. If not, then $C_p(F)$ is a nontrivial arc of
$\partial\Bbb D$ on which $\varphi=p$. In either case, the boundary
uniqueness theorem implies that $\varphi$ is constant, a contradiction.
\end{proof}

We say that a complex affine hyperplane $H$ is a \emph{complex supporting
hyperplane} of a convex domain $G$ at $q\in\partial G$ if $q\in H$ and
$H\cap G=\varnothing$. Such a hyperplane is unique if $\partial G$ is
$C^1$-smooth near $q$.

\begin{proposition}\label{7}
Let $D\subset\Bbb C^N$ be a bounded domain which is $\Bbb C$-strictly
convexifiable at $p\in\partial D$, where $U$ and $\Phi$ can be chosen so
that $\Phi(D\cap U)$ has a unique complex supporting hyperplane at
$\Phi(p)$. Then, for any $o\in D$,
$$\lim_{z,w\to p}(z|w)_o=\infty.$$
\end{proposition}

In particular, there is no geodesic loop at $p$, i.e., no real Kobayashi
geodesic $\gamma:\Bbb R\to D$ such that
$\lim_{t\to-\infty}\gamma(t)=\lim_{t\to+\infty}\gamma(t)=p$.

For bounded convex domains with Dini-smooth boundary, this is known
(see \cite[Proposition~5.1]{M} and \cite[Subsection~2.2]{N}).

\begin{proof}
Let first $D$ be $\Bbb C$-strictly convex and $p=0$. Suppose that
$x_j,y_j\to0$ and $(x_j|y_j)_o\le M$. Let $\varphi_j$ be a complex
geodesic with $\varphi_j(a_j)=x_j$ and $\varphi_j(b_j)=y_j$, and let
$F_j$ be a Lempert left inverse of $\varphi_j$, with fibers
$D\cap H^j_\lambda$. We may
assume that $F_j(o)=0$. Then
$$k_{\Bbb D}(a_j,b_j)=k_D(x_j,y_j)\ge k_D(o,x_j)+k_D(o,y_j)-2M
\ge k_{\Bbb D}(0,a_j)+k_{\Bbb D}(0,b_j)-2M,$$
so $k_{\Bbb D}(0,a_j)\ge k_D(o,x_j)-2M$ and the geodesics $[a_j,b_j]$
meet a fixed compact subset of $\Bbb D$, say at $e_j\to e$.

The real geodesics $\sigma_j=\varphi_j([a_j,b_j])$ tend to $0$. Indeed,
otherwise, by Theorem~\ref{2}, they meet a fixed compact subset of $D$,
and then, by the proof of \cite[Lemma~3.1]{BNT}, a limit of suitable
reparametrizations of $\varphi_j$ is a complex geodesic $\psi$ with
$\psi(-1)=\psi(1)=0$, which contradicts the injectivity of $\psi$ on
$\overline{\Bbb D}$ (see Proposition~\ref{6}).
So, passing to a subsequence, $\varphi_j\to\varphi$ locally uniformly on
$\Bbb D$, where $\varphi(e)=0$, and hence $\varphi\equiv0$ by
$\Bbb C$-strict convexity. We may also assume that $F_j\to F$ locally
uniformly on $D$.

The function $F$ is not constant. Indeed, if $\xi_j$ lies on a real
geodesic joining $o$ and $x_j$, and $k_D(o,\xi_j)=t>2M$, then
$k_{\Bbb D}(0,F_j(\xi_j))\ge k_{\Bbb D}(0,a_j)-k_D(\xi_j,x_j)\ge t-2M$.

Let $w\in D$ and $\lambda_j=F_j(w)$. Since $F$ is not constant,
$\lambda_j\to F(w)\in\Bbb D$, and hence $\varphi_j(\lambda_j)\to0$.
As $H^j_{\lambda_j}$ contains $w$ and $\varphi_j(\lambda_j)$, a limit of
these hyperplanes contains the complex line $\Bbb Cw$, and hence $F$ is
constant on $D\cap\Bbb Cw$.
On the other hand, if $\{L=0\}$ is the unique complex supporting
hyperplane of $D$ at $0$, then any complex line $\Bbb Cv$ with $L(v)=1$
meets $D$ (see \cite[Section~2]{BNT}). So $g(v)=F|_{D\cap\Bbb Cv}$ is a
bounded holomorphic function on $\{L=1\}$. By Liouville's theorem, $g$
and hence $F$ is constant, a contradiction.

In the general case, we may assume that $G=\Phi(D\cap U)$ is bounded
and $\Phi$ is biholomorphic near $\overline U$.
Arguing as in the proof of \cite[Theorem~1.4]{BNT} ((see, e.g., the proof of
\cite[Theorem~6.13]{BNT}), we find a neighborhood $V$ of $p$ and $C>0$
such that $k_{D\cap U}\le k_D+C$ on $D\cap V$. Since
$k_D\le k_{D\cap U}$, for a fixed $o'\in D\cap V$ we get
$$(z|w)_o\ge(z|w)^{D\cap U}_{o'}-C-k_D(o,o'),\qquad z,w\in D\cap V,$$
where $(\cdot|\cdot)^{D\cap U}_{o'}$ denotes the Gromov product with
respect to $k_{D\cap U}$. So the result follows from the convex case
applied to $G$.
\end{proof}

The following example, found with the assistance of GPT-6.2 Sol (OpenAI),
shows that the complex geodesic through two points need not be unique if one
or both of them lie on the boundary, even in a strictly convex domain.

\begin{example}\label{8}
Fix $\varepsilon\in(0,1/8]$ and set
$a(\zeta)=(1-\varepsilon)\zeta+\varepsilon\zeta^3$. Then the domain
$$D=\{(z,w)\in\Bbb C^2:
|z|^2+|w-a(z)|^2<1,\quad |w|^2+|z-a(w)|^2<1\}$$
is bounded and strictly convex, and the maps
$f(\zeta)=(\zeta,a(\zeta))$ and $g(\zeta)=(a(\zeta),\zeta)$
are complex geodesics with different images satisfying
$f(0)=g(0)=(0,0)$ and $f(\pm1)=g(\pm1)=(\pm1,\pm1)$.
Moreover, $\partial D$ is not $C^1$-smooth at the points $(\pm1,\pm1)$.
\end{example}

\begin{proof}
To verify strict convexity, consider $\rho_1(z,w)=|z|^2+|w-a(z)|^2$ and
$\rho_2(z,w)=\rho_1(w,z)$. The set $\{\rho_1\le1\}$ lies in the convex compact set
$$P=\{(z,w)\in\Bbb C^2:|z|\le1,\ |w-(1-\varepsilon)z|\le1+\varepsilon\},$$
on which $|u|\le1+2\varepsilon$, where $u=w-a(z)$.
Hence, on $P$, the real Hessian form of $\rho_1$ on a vector
$v=(v_1,v_2)\neq0$ is
$$2|v_1|^2+2|v_2-a'(z)v_1|^2
-12\varepsilon\operatorname{Re}\bigl(z\bar uv_1^2\bigr)
\ge2(1-6\varepsilon-12\varepsilon^2)|v_1|^2+2|v_2-a'(z)v_1|^2>0,$$
as $6\varepsilon+12\varepsilon^2<1$.
So $\{\rho_1<1\}$ and, by symmetry, $\{\rho_2<1\}$ are strictly convex.
Their intersection $D$ is strictly convex and contained in $\Bbb D^2$.

Next, write $a(\zeta)=\zeta b(\zeta)$, where
$b(\zeta)=1-\varepsilon+\varepsilon\zeta^2$. For $\zeta\in\overline{\Bbb D}$,
we have $|b(\zeta)|\le1$ and
$$1-|b(\zeta)|^2=\varepsilon(1-\varepsilon)|1-\zeta^2|^2
+\varepsilon(1-|\zeta|^4)\ge\varepsilon(1-\varepsilon)|1-\zeta^2|^2.$$
Moreover, $1-a(\zeta)^2=(1-\zeta^2)q(\zeta)$, where
$q(\zeta)=1+(2\varepsilon-\varepsilon^2)\zeta^2+\varepsilon^2\zeta^4$,
so that $|q|\le1+2\varepsilon$ on $\overline{\Bbb D}$, and
$$\zeta-a(a(\zeta))
=\varepsilon\zeta(1-\zeta^2)\bigl(1+q(\zeta)b(\zeta)\bigr).$$
Hence $|\zeta-a(a(\zeta))|\le2\varepsilon(1+\varepsilon)|\zeta||1-\zeta^2|$.
Since $4\varepsilon(1+\varepsilon)^2<1-\varepsilon$, it follows that
$$\rho_2(f(\zeta))=\rho_1(g(\zeta))
=|a(\zeta)|^2+|\zeta-a(a(\zeta))|^2\le|\zeta|^2=\rho_1(f(\zeta))=\rho_2(g(\zeta)),
\qquad\zeta\in\overline{\Bbb D}.$$
Hence $f(\Bbb D)\subset D$ and $g(\Bbb D)\subset D$. The coordinate projections
are holomorphic left inverses of $f$ and $g$, respectively, so both maps are complex
geodesics. Their images differ, since $f'(0)=(1,1-\varepsilon)$ and
$g'(0)=(1-\varepsilon,1)$ are not proportional.

Finally, since $D\subset\Bbb D^2$ and $(\pm1,\pm1)\in\partial D$, both
$\{z=\pm1\}$ and $\{w=\pm1\}$ are complex supporting hyperplanes of $D$
at $(\pm1,\pm1)$, so $\partial D$ is not $C^1$-smooth at these points.
\end{proof}


\begin{thebibliography}{99}

\bibitem{BNT} F.~Bracci, N.~Nikolov, and P.~J.~Thomas,
\emph{Visibility of Kobayashi geodesics in convex domains and related properties},
Math. Z. \textbf{301} (2022), 2011--2035.

\bibitem{BO} F.~Bracci and A.~Y.~\"Okten,
\emph{Some open questions and conjectures about visibility and iteration in
bounded convex domains in $\Bbb C^N$},
Complex Anal. Synerg. \textbf{11} (2025), Paper No.~23.

\bibitem{C} A.~Chavan,
\emph{Burns--Krantz rigidity for convex complex ellipsoids},
arXiv:2611.41139.

\bibitem{F} S.~Frankel,
\emph{Complex geometry of convex domains that cover varieties},
Acta Math. \textbf{163} (1989), 109--149.

\bibitem{JP} M.~Jarnicki and P.~Pflug,
\emph{Invariant Distances and Metrics in Complex Analysis},
2nd ed., De Gruyter, Berlin, 2013.

\bibitem{M} A.~Maitra,
\emph{On the continuous extension of Kobayashi isometries},
Proc. Amer. Math. Soc. \textbf{148} (2020), 3437--3451.

\bibitem{N} N.~Nikolov,
\emph{Comparison and localization of invariant functions on strongly
pseudoconvex domains},
Bull. Lond. Math. Soc. \textbf{55} (2023), 2052--2061.

\bibitem{NS} N.~Nikolov and A.~D.~Sarkar,
\emph{Kobayashi visibility of strictly convex domains},
Int. J. Math. (2026), 2650095, doi:10.1142/S0129167X26500953.

\bibitem{NZ} N.~Nikolov and W.~Zwonek,
\emph{Convexity properties of Kobayashi balls in Lempert domains},
arXiv:2611.36246.

\bibitem{Z} W.~Zwonek,
\emph{On left inverses in the Lempert theorem},
Proc. Amer. Math. Soc. (to appear); arXiv:2511.22301.

\end{thebibliography}
\end{document}